\documentclass[12pt,reqno]{amsart}
\usepackage{amssymb,mathtools,enumitem,cite,fullpage}
\usepackage[T1]{fontenc}
\usepackage{lmodern}
\usepackage{hyperref,microtype}

\newtheorem{theorem}{Theorem}[section]
\newtheorem{proposition}[theorem]{Proposition}
\newtheorem{lemma}[theorem]{Lemma}
\newtheorem{observation}[theorem]{Observation}
\newtheorem{claim}{Claim}[section]

\newenvironment{poc}[1]
  {%
   \begin{proof}[Proof of Claim~\ref{#1}]}
  {\end{proof}}

\renewcommand{\Pr}{\mathbb P}

\renewcommand{\le}{\leqslant}
\renewcommand{\ge}{\geqslant}
\setlist[enumerate,1]{label=\textup{(\roman*)},leftmargin=*}

\title{Ramsey threshold for matchings in random graphs}

\author{Zijian Ren}
\address{School of Mathematical Sciences and LPMC, Nankai University,
Tianjin, 300071, China}
\email{2120250113@mail.nankai.edu.cn}

\author{Zhifei Yan}
\address{ECOPRO, Institute for Basic Science, 55 Expo-ro, Yuseong-gu,
Daejeon, 34126, Republic of Korea}
\email{zhifeiyan@ibs.re.kr}

\date{}

\begin{document}

\begin{abstract}
Cockayne and Lorimer proved that every $r$-edge-colouring of $K_n$
contains a monochromatic matching of size
$\lfloor(n+r-1)/(r+1)\rfloor$.
We determine the sharp threshold for this exact bound appearing in $G(n,p)$.
For $r\ge2$ and $n=(r+1)m$, the threshold for $G(n,p)$ containing a monochromatic matching of size $m$ in any $r$-edge-colouring is
$$
p_0=1-\left(\frac{2}{r+1}\right)^{1/r}.
$$
The obstruction is an independent $r$-set with at least $2m-1$ common non-neighbours outside the set.
We also give a hitting-time characterization: with high probability, the matching property first holds in the random graph process when the last such obstruction disappears.
\end{abstract}

\maketitle

\section{Introduction}\label{sec:intro}

Ramsey theory asks which patterns must appear in an arbitrary colouring. A classical question is how many disjoint edges of one colour we can find in an edge-coloured complete graph. Cockayne and Lorimer~\cite{CL} showed that with $r$ colours the exact guarantee
on $K_n$ is 
$$\bigg\lfloor\frac{n+r-1}{r+1}\bigg\rfloor.$$
And a simple construction shows this bound is also optimal\footnote{Writing $m=\lfloor(n+r-1)/(r+1)\rfloor$, partition the vertices into ordered sets $V_1,\ldots,V_r$ with $|V_i|\le m$ for $i<r$ and $|V_r|\le 2m+1$, and colour each edge by the first set it meets, so that every monochromatic matching has at most $m$ edges.}.

How much of that guarantee survives if we keep edges at random? Recently, the transference theorem of Gishboliner, Glock, Michaeli and Sgueglia~\cite{GGMS} gives an answer to leading order for general uniform hypergraphs. In the graph case, for any fixed $\varepsilon>0$, with high probability every $r$-edge-colouring of $G(n,p)$ has a monochromatic matching
of size at least 
$$(1-\varepsilon)\cdot \frac{n}{r+1}$$
when
$p\ge C(r,\varepsilon)/n$. This case was established earlier by Gishboliner, Krivelevich and Michaeli~\cite{GKM}, in which they studied the colour discrepancy of Hamilton cycles in random graphs. Gishboliner, Glock, Michaeli and Sgueglia~\cite[Section~4]{GGMS} ask for the density threshold at which every colouring has a matching of the full size guaranteed by the complete graph.

The recent work of Liu, Turevskii, Wang and the second author~\cite{LTWY} gives a distinct
way to study colourings with small matchings. They reduced colourings of pseudorandom hosts to block colourings of a complete host, with an $o(n)$ error in the matching bound, and recovered the exact bound for hosts with near-complete minimum degree. In the random graph, a few vertices outside the blocks can determine whether the bound holds. Their number varies with the residue class of $n$, and so does the threshold. Thus an $o(n)$ error does not determine the exact matching size.

We determine the threshold for the exact
Cockayne--Lorimer matching bound. Write $G\xrightarrow{r}mK_2$ if
every $r$-edge-colouring of $G$ contains a monochromatic matching
of size $m$.

\begin{theorem}[threshold]\label{thm:threshold}
Let $r\ge2$, $1\le s\le r+1$, let $n=(r+1)m-r+s$
and let 
$$p_0=1-\left(\frac{2}{r+1}\right)^{1/s}.$$
Then for fixed $p\in[0,1]$, as $m\to\infty$,
$$
 \Pr\bigl(G(n,p)\xrightarrow{r}mK_2\bigr)
 =
 \begin{cases}
  1-o(1), & \text{if}\quad p>p_0,\\
  o(1), & \text{if}\quad p\le p_0.
 \end{cases}
$$
\end{theorem}

To see why the vertices outside the blocks matter, return to the red--blue example. In a graph on $3m$ vertices, two vertices can stay outside both blocks if they are non-adjacent and both miss the whole red block. Thus a non-adjacent pair with at least
$2m-1$ common non-neighbours lets us reuse the colouring. A fixed pair has $(n-2)(1-p)^2$ common non-neighbours in expectation. This is about the size of the red block when $p=1-\sqrt{2/3}$.

In general, an \emph{obstruction} is an independent $s$-set $X$ with at least $2m-1$ common non-neighbours outside $X$. Choose $2m-1$ of these for the large block and divide the remaining vertices outside $X$ into $r-1$ sets of size $m-1$. Give an edge the colour of the first small set it meets, using colour $r$ for edges inside the large block. This keeps the matching number of each colour at most $m-1$.

We can follow the obstructions as edges are added. Start with the empty graph on $n$ vertices and add the edges of $K_n$ in a uniformly random order, writing $G_t$ for the graph after $t$ additions. Let $\tau_{\mathrm{obs}}$ be the first step with no obstruction, and let $\tau_{\mathrm{match}}$ be the first step
with 
$$G_t\xrightarrow{r}mK_2.$$
A surviving obstruction still
gives a colouring that avoids a matching of size $m$, so $\tau_{\mathrm{obs}}\le\tau_{\mathrm{match}}$. Does adding the edge that destroys the last obstruction already guarantee the matching in every colouring? Our second result gives a positive answer.

\begin{theorem}[hitting time]\label{thm:hitting}
Let $r\ge2$ and $1\le s\le r+1$. In the random graph
process on $n=(r+1)m-r+s$ vertices, as $m\to\infty$,
$$\Pr\bigl(\tau_{\mathrm{match}}=\tau_{\mathrm{obs}}\bigr)=1-o(1).$$
\end{theorem}

Related results include the hypergraph and minimum-degree extensions~\cite{AFL,ORR}, bounds for hosts with no large balanced bipartite holes~\cite{KM,NW}, and descriptions of extremal colourings of complete hosts~\cite{KLY}.

 Section~\ref{sec:deterministic} characterises failure of the
matching property by an obstruction under two conditions on the
host, and Section~\ref{sec:random} uses this characterisation
to prove the threshold and hitting-time theorems. Section~\ref{sec:concluding} discusses the extension to hypergraphs.

\medskip

\section{Finding the obstruction}\label{sec:deterministic}

We use two properties of the host to show that every colouring
with small matchings gives an obstruction.

\begin{proposition}\label{prop:obstruction}
Fix integers $r\ge2$ and $1\le s\le r+1$, and constants $c,\delta>0$.
For large enough $m$, set $n=(r+1)m-r+s$ and $h=\lceil\sqrt n\rceil$.
Suppose $G$ is an $n$-vertex graph with the following properties.
\begin{enumerate}
 \item Any two disjoint sets $P,Q$ of size at least $h$ have at
       least $c|P||Q|$ edges between them.
 \item Every $(s+1)$-set has at most $2m-\delta n$ common
       non-neighbours outside the set.
\end{enumerate}
Then every $r$-edge-colouring of $G$ contains a monochromatic matching
of size $m$ if and only if $G$ has no independent $s$-set with at least
$2m-1$ common non-neighbours outside the set.
\end{proposition}

The easy direction does not require either condition on the host.

\begin{observation}\label{obs:obstruction-colouring}
Let $n=(r+1)m-r+s$. If an $n$-vertex graph $G$ contains an
independent $s$-set with at least $2m-1$ common non-neighbours
outside the set, then $G$ admits an $r$-edge-colouring with no
monochromatic matching of size $m$.
\end{observation}

\begin{proof}
Let $X$ be such an independent set, and choose $2m-1$ of its
common non-neighbours to form a set $C$. The remaining
$(r-1)(m-1)$ vertices can be partitioned into sets
$V_1,\ldots,V_{r-1}$ of size $m-1$. Colour each edge meeting
one of these sets by the smallest index of a set it meets.
Every remaining edge lies inside $C$, since $X$ is independent
and has no edges to $C$; give these edges colour $r$.
For $i<r$, every edge of colour $i$ meets $V_i$, so its matching
number is at most $m-1$. Every edge of colour $r$ has both
endpoints in $C$, so its matching number is also at most $m-1$.
\end{proof}

It remains to prove the converse. We argue contrapositively:
starting with an arbitrary colouring with no monochromatic
matching of size $m$, we find an obstruction. Fix a graph
$G$ satisfying \textup{(i)} and \textup{(ii)}, and let
$G_1,\ldots,G_r$ be the spanning colour graphs of such a
colouring. Thus $\nu(G_i)\le m-1$ for every $i$. We first
find sets $U_1,\ldots,U_{r-1}$ of size $m-1+O(h)$ and a
component of order $2m+O(h)$ in the remaining colour.
We then bound the number of remaining vertices and use
the Tutte--Berge formula again to determine the sizes exactly.
The notation
introduced in the following five steps refers to this fixed
graph and colouring.

\medskip
\noindent\textbf{Step 1: Applying the Tutte--Berge formula.}
We first use the following formula to relate each matching
number to the sizes of a vertex set and the components
remaining after its deletion~\cite[Chapter~3]{LP}.

\begin{theorem}[Tutte--Berge]\label{thm:tutte-berge}
For every graph $H$,
$$
 \nu(H)=\min_{W\subseteq V(H)}
 \left\{|W|+\sum_{D\in\mathcal C(H-W)}
                  \left\lfloor\frac{|D|}{2}\right\rfloor\right\},
$$
where $\mathcal C(H-W)$ denotes the set of components of
$H-W=H[V(H)\setminus W]$.
\end{theorem}

Applying Theorem~\ref{thm:tutte-berge} to each colour graph,
choose a set $U_i\subseteq V(G)$ such that
\begin{equation}\label{eq:TB}
 |U_i|+\sum_{D\in\mathcal C(G_i-U_i)}
             \left\lfloor\frac{|D|}{2}\right\rfloor
 =\nu(G_i)\le m-1,
\end{equation}
where $\mathcal C(G_i-U_i)$ denotes the set of components of
$G_i-U_i$. A matching has at most $|U_i|$ edges incident
with $U_i$; all other matching edges lie within components
of $G_i-U_i$.

Set
$U=\bigcup_i U_i.$
Call a component \emph{large} if it has
at least $h$ vertices, and let $L_i$ be the union of the large
components of $G_i-U_i$. A vertex in a smaller component has
fewer than $h$ neighbours of colour $i$ outside $U_i$. And there are at most $n/h$ large components, and replacing each $\lfloor |D|/2\rfloor$ by $|D|/2$ increases the sum by at most $1/2$ per component. Hence
\begin{equation}\label{eq:large-components-bound}
 |U_i|+\frac{|L_i|}{2}\le m-1+\frac{n}{2h}.
\end{equation}
The sets belonging to different colours need not be disjoint.

\medskip
\noindent\textbf{Step 2: Finding a colour that covers almost all vertices outside $U$.}
We next show that, for some colour $i$, the large components
of $G_i-U_i$ contain almost all vertices outside $U$. We use
\eqref{eq:large-components-bound} to find many vertices that belong to
exactly one $L_i$, and then apply condition~\textup{(i)}.

\begin{lemma}\label{lem:large-colour}
There exists a colour $i$ such that
$|V(G)\setminus(U\cup L_i)|<h$.
\end{lemma}

\begin{proof}
Give each vertex one unit of weight for each $U_i$ containing
it and half a unit for each $L_i$ containing it. By
\eqref{eq:large-components-bound}, the total weight is at most
$r(m-1)+O(h)=n-m+O(h)$.

A vertex of weight zero lies outside $U$ and belongs to a
small component in every colour after deleting the corresponding
$U_i$. It therefore has at most $rh$ neighbours outside $U$.
If there were $h$ such vertices, choose them to form a set $P$
and set $Q=V(G)\setminus(U\cup P)$. Since
$|U|\le r(m-1)$, we have $|Q|\ge m+s-h=\Omega(n)$.
Condition~\textup{(i)} would give
$$e_G(P,Q)\ge c|P||Q|>rh|P|,$$
a contradiction.
Thus fewer than $h$ vertices have weight zero.

Let $b$ count the vertices of weight $1/2$. All other nonzero
weights are at least one, so the total weight is at least
$n-h-b/2$. Comparing the two bounds gives $b\ge2m-O(h)$.
Each vertex of weight $1/2$ lies outside $U$ and belongs to
exactly one $L_i$. Thus, for some colour $i$, there is a set
$B\subseteq L_i\setminus U$ of linear size such that
$B\cap L_j=\varnothing$ for every $j\ne i$.

A vertex outside $U\cup L_i$ has no neighbours in $B$ in
colour $i$. In any other colour $j$, its neighbours in $B$
lie in its component of $G_j-U_j$, which is small whenever
it meets $B$. Thus it has at most $(r-1)h$ neighbours in $B$.
If $h$ vertices outside $U\cup L_i$ formed a set $P$, then
$$
 e_G(P,B)\le (r-1)h|P|<c|P||B|,
$$
contrary to \textup{(i)}.
\end{proof}

\medskip
\noindent\textbf{Step 3: Finding a large component.}
Relabel the colour from Lemma~\ref{lem:large-colour} as $r$.
For $i<r$, set $d_i=m-1-|U_i|\ge0$. We first show that
$|U_r|+\sum_{i<r}d_i=O(h)$, which bounds the degrees outside
$U$ in colours other than $r$. Condition~\textup{(i)} will
then imply that one component of $G_r-U_r$ contains almost
all of $L_r\setminus U$.

\begin{lemma}\label{lem:large-component}
We have
\begin{equation}\label{eq:remaining-bound}
 |U_r|+\sum_{i<r}d_i\le2h-s-1.
\end{equation}
Every vertex outside $U$ has at most $4h$ neighbours outside
$U$ in colours other than $r$. Moreover, some component $C$
of $G_r-U_r$ satisfies $|C\setminus U|\ge2m-O(h)$.
\end{lemma}

\begin{proof}
By Lemma~\ref{lem:large-colour} and \eqref{eq:large-components-bound},
$$
 n-h\le |U\cup L_r|\le\sum_i|U_i|+|L_r|
 \le (r+1)(m-1)+h-|U_r|-\sum_{i<r}d_i.
$$
Here we used $n/h\le h$. Since
$n=(r+1)(m-1)+s+1$, this gives
\eqref{eq:remaining-bound}. In particular,
$|U|\le(r-1)(m-1)+O(h)$, and hence
$$
 |L_r\setminus U|\ge n-h-|U|\ge2m-O(h).
$$

For $i<r$, the component sum in \eqref{eq:TB} is at most
$d_i$, so every component of $G_i-U_i$ has at most $2d_i+1$
vertices. Each vertex outside $U$ consequently has at most
$2\sum_{i<r}d_i\le4h$ neighbours outside $U$ in colours
other than $r$.

Set $S=L_r\setminus U$. Suppose no component of $G_r-U_r$
contains all but fewer than $h$ vertices of $S$. We can then
split $S$ along component boundaries into sets $P,Q$ of size
at least $h$. Indeed, if some component meets $S$ in at least
$h$ vertices, take that intersection as $P$; the assumption
gives $|Q|\ge h$. Otherwise, collect component intersections
until their union $P$ first reaches $h$. Then $|P|<2h$,
so the remaining set $Q$ has linear size.

All edges between $P$ and $Q$ have colours other than $r$.
Applying the degree bound from the smaller side gives
$$
 e_G(P,Q)\le4h\min\{|P|,|Q|\}.
$$
But $\max\{|P|,|Q|\}\ge |S|/2=\Omega(n)$, so this contradicts
$e_G(P,Q)\ge c|P||Q|$. Thus there is a component $C$ containing
all but fewer than $h$ vertices of $S$, as required.
\end{proof}

\medskip
\noindent\textbf{Step 4: Bounding the number of remaining vertices.}
Fix the component $C$ from Lemma~\ref{lem:large-component},
and set $Y=V(G)\setminus(U\cup C)$. Each vertex of $Y$ has
only $O(h)$ neighbours in $C\setminus U$. We now apply
condition~\textup{(ii)} to prove $|Y|\le s$.

\begin{lemma}\label{lem:remaining-vertices}
We have $|Y|\le s$.
\end{lemma}

\begin{proof}
Each vertex of $Y$ has no colour-$r$ neighbours in
$C\setminus U$ and, by Lemma~\ref{lem:large-component}, at
most $4h$ neighbours there in the other colours. Any $s+1$
vertices of $Y$ would therefore have at least
$$
 |C\setminus U|-4(s+1)h\ge2m-O(h)
$$
common non-neighbours in $C\setminus U$, all outside the
chosen $(s+1)$-set. Since $h=o(n)$, this exceeds
$2m-\delta n$ for large $m$, contrary to \textup{(ii)}.
\end{proof}

\medskip
\noindent\textbf{Step 5: Determining the sets exactly.}
We now use the Tutte--Berge inequalities to prove $|Y|\ge s$.
Together with Step~4, this forces equality in the size
estimates and determines the sizes and intersections of
$C,U_1,\ldots,U_{r-1}$. These equalities will also show that
$Y$ is independent and has no edges to $C$.

\begin{lemma}\label{lem:exact-obstruction}
The sets $C,U_1,\ldots,U_{r-1},Y$ form a partition of $V(G)$,
with
$$
 |C|=2m-1,\qquad |U_i|=m-1\quad(i<r),\qquad |Y|=s.
$$
Every edge of colour $i<r$ meets $U_i$, and every edge of
colour $r$ lies inside $C$. In particular, $Y$ is independent
and has no edges to $C$.
\end{lemma}

\begin{proof}
Let $v$ be the sum of $\lfloor |D|/2\rfloor$ over the
components of $G_r-U_r$ other than $C$. By \eqref{eq:TB},
$$
 |C|\le2m-1-2|U_r|-2v.
$$
Combining this with Lemma~\ref{lem:remaining-vertices}, we obtain
$$
 s\ge |Y|
   =n-|U\cup C|
   \ge n-\sum_i|U_i|-|C|
   \ge s+|U_r|+2v+\sum_{i<r}d_i.
$$
All terms after $s$ are non-negative, so equality holds
throughout. It follows that $|Y|=s$, $|U_r|=v=0$ and
$d_i=0$ for every $i<r$. Equality also gives 
$|C|=2m-1$
and 
$$|U\cup C|=\sum_i|U_i|+|C|,$$
forcing
$C,U_1,\ldots,U_{r-1}$ to be pairwise disjoint.
Together with $Y$, we get the partition.

For $i<r$, we have $|U_i|=m-1$, so the component sum in
\eqref{eq:TB} is zero. Every component of $G_i-U_i$ is
therefore a singleton, and every edge of colour $i$ meets
$U_i$. As $U_r=\varnothing$ and $v=0$, every colour-$r$
edge lies inside $C$. No edge inside $Y$ or between $Y$
and $C$ can have any of these colours, proving the last
assertion.
\end{proof}

Gathering the five steps together, we are ready to finish Proposition~\ref{prop:obstruction}.

\begin{proof}[Proof of Proposition~\ref{prop:obstruction}]
Observation~\ref{obs:obstruction-colouring} gives the easy
direction. Conversely, suppose that a colouring has no
monochromatic matching of size $m$. Choose the sets $U_i$
as in Step~1. Lemmas~\ref{lem:large-colour}
and~\ref{lem:large-component} identify a colour and its
large component $C$. Lemma~\ref{lem:remaining-vertices} bounds $|Y|$,
and Lemma~\ref{lem:exact-obstruction}
shows that $Y$ is an independent $s$-set with all $2m-1$
vertices of $C$ as common non-neighbours. This is the
required obstruction.
\end{proof}

\section{Proof of theorems}\label{sec:random}

In this section we prove Theorems~\ref{thm:threshold}
and~\ref{thm:hitting} based on the obstruction Proposition~\ref{prop:obstruction}.

\begin{proof}[Proof of Theorem~\ref{thm:threshold}]
Give each edge of $K_n$ an independent uniform label in $[0,1]$,
and let $H(p)$ consist of the edges with labels at most $p$.
Then $H(p)$ has distribution $G(n,p)$. For disjoint sets $X,W$,
the number of common non-neighbours of $X$ in $W$ is distributed
as 
$\operatorname{Bin}(|W|,(1-p)^{|X|}),$
since the edges to $X$ tested by
distinct vertices of $W$ are disjoint.

\begin{claim}\label{clm:obstruction-at-threshold}
With high probability, $H(p_0)$ contains an obstruction.
\end{claim}

\begin{poc}{clm:obstruction-at-threshold}
Choose $k=\lfloor n^{1/3}\rfloor$ disjoint $s$-sets and let
$W$ be the set of remaining vertices. For each set $X$,
the number of its common non-neighbours in $W$ has distribution
$$\operatorname{Bin}\left(n-sk,~ \frac{2}{r+1}\right),$$
since $(1-p_0)^s=2/(r+1)$.
Its mean differs from $2m-1$ by $O(n^{1/3})$ and its standard
deviation is of order $\sqrt n$. By the central limit theorem,
it is at least $2m-1$ with probability $1/2+o(1)$.

Independently, $X$ has no internal edges with probability
$(1-p_0)^{\binom{s}{2}}$. The test for $X$ uses only edges
inside $X$ and edges between $X$ and $W$. Different tests use
disjoint collections of edges, so the $k$ tests are independent.
Each succeeds with probability bounded away from zero, and
$k\to\infty$. Hence at least one chosen set is an obstruction
with high probability.
\end{poc}

\begin{claim}\label{clm:host-at-threshold}
With high probability, $H(p_0)$ satisfies both conditions of
Proposition~\ref{prop:obstruction} for some fixed $c,\delta>0$.
\end{claim}

\begin{poc}{clm:host-at-threshold}
Write $h=\lceil\sqrt n\rceil$. For disjoint sets of size $h$,
the number of edges between them has mean $p_0h^2$, and the
probability that the cut density is below $p_0/2$ is
$\exp(-\Omega(h^2))$ by a Chernoff bound. There are at most
$n^{2h}$ such cuts, so with high probability every one has
density at least $p_0/2$. Averaging over $h$-subsets of both
sides gives the same lower bound for all larger cuts.

For an $(s+1)$-set, the expected number of common non-neighbours is
$(n-s-1)(1-p_0)^{s+1}$. Since $(1-p_0)^{s+1}<2/(r+1)$,
the mean is at most $2m-2\delta n$ for some fixed $\delta>0$
and all large $n$. A Chernoff bound gives an exponentially
small probability of exceeding $2m-\delta n$, and a union
bound over the $(s+1)$-sets gives the second condition.
\end{poc}

For $p\le p_0$, the obstruction from
Claim~\ref{clm:obstruction-at-threshold} remains in $H(p)$,
since deleting edges preserves it. Its colouring gives the
lower branch of the theorem.

For fixed $p>p_0$, we have $(1-p)^s<2/(r+1)$, so the mean
number of common non-neighbours of an $s$-set in $H(p)$ is
below $2m-1$ by a linear margin. A Chernoff bound and a union
bound show that with high probability no $s$-set has as many as
$2m-1$ common non-neighbours. Thus $H(p)$ has no obstruction.
Adding edges increases cut densities and decreases common
non-neighbour counts, so both conditions of
Claim~\ref{clm:host-at-threshold} hold in $H(p)$. The proposition
gives $H(p)\xrightarrow{r}mK_2$ with high probability.
\end{proof}

Finally, we finish with the proof of Theorem~\ref{thm:hitting}.

\begin{proof}[Proof of Theorem~\ref{thm:hitting}]
Order the edge labels from the preceding proof to obtain the
random graph process $(G_t)$. Let $T=|E(H(p_0))|$, so that
$G_T=H(p_0)$. By Claims~\ref{clm:obstruction-at-threshold}
and~\ref{clm:host-at-threshold}, with high probability $G_T$
has an obstruction and satisfies both conditions of
Proposition~\ref{prop:obstruction}. The same obstruction was
present at every earlier step, so both hitting times exceed $T$.
For every $t\ge T$ the two conditions still hold, and the
proposition gives $G_t\xrightarrow{r}mK_2$ exactly when $G_t$
has no obstruction. Hence the two hitting times coincide.
\end{proof}

\section{Concluding remarks}\label{sec:concluding}

We determined the sharp threshold for the exact Cockayne--Lorimer
bound in random graphs and characterised the hitting time by the
disappearance of the last obstruction.
A natural next question is to determine the sharp threshold for
the exact Alon--Frankl--Lov\'asz bound~\cite{AFL} in random
hypergraphs.

Consider, for example, the random $3$-uniform hypergraph
$G^{(3)}(n,p)$, for fixed $r\ge2$, with target matching size
$m=\lfloor(n+r-1)/(r+2)\rfloor$.
Block colourings with a bounded exceptional set give obstructions
with high probability when $p=o(1/n)$: the edges meeting that set
can be avoided by deleting $o(n)$ other vertices, leaving room
for a block of size $3m-1$.
The critical rigidity and absorption techniques of~\cite{LTWY}
suggest an approach to upper bounds: recover canonical edge
profiles, absorb the exceptional vertices, and complete the
matching by switching.
Finding uniform pair-degree would already require
$np\gg\log n$, introducing a logarithmic loss relative to the
lower scale $1/n$.
Moreover, the difficulty is not limited to this loss.
In the original cyclic switching argument ~\cite{LTWY}, a matching and root
edge prescribed independently of the host give $O(n^2)$ candidate
switches, each requiring three new edges. Their expected number is
$O(n^2p^3)$, which is $o(1)$ even for $p$ of order $(\log n)/n$.
Thus the dense switching lemma cannot simply be reused, and
these local estimates alone do not establish a matching upper
bound.
New ideas are needed for sparse matching completion and for an
exact characterisation of the obstructions that determine the
sharp threshold.

\medskip

\textbf{AI Usage.} No AI tools are used in this paper.

\medskip

\bibliographystyle{amsplain}
\bibliography{monochromatic_matching_threshold}

\end{document}